\documentclass[11pt,a4paper]{article}

\usepackage[utf8]{inputenc}
\usepackage[T1]{fontenc}
\usepackage{lmodern}
\usepackage[english]{babel}
\usepackage{geometry}
\usepackage{xcolor}
\usepackage{setspace}
\usepackage{amsmath,amsfonts,amscd,bezier}
\usepackage{amsthm}
\usepackage{import}
\usepackage{amssymb}
\usepackage{graphicx}
\usepackage{fancyhdr}
\usepackage{indentfirst}
\usepackage{xfrac}
\usepackage{imakeidx}
\usepackage{enumitem}
\usepackage{authblk}
\usepackage{titlesec}
\usepackage[
    colorlinks=true,
    linkcolor=blue,
    citecolor=red,
    urlcolor=cyan
]{hyperref}

\newcommand{\keywords}[1]{%
    \par\medskip
    \noindent\textbf{Keywords:} #1.
}

\newtheorem{theorem}{Teorema}[section]
\newtheorem{proposition}[theorem]{Proposition}
\newtheorem{lemma}[theorem]{Lemma}
\newtheorem{corollary}[theorem]{Corollary}

\theoremstyle{Definition}
\newtheorem{definition}[theorem]{Definition}
\newtheorem{example}{Example}

\theoremstyle{remark}
\newtheorem{remark}[theorem]{Remark}

\titleformat{\section}
    {\large\bfseries}
    {\thesection.}
    {0.5em}
    {}

\newcommand{\bb}{\mathbb}
\newcommand{\RU}{R^{\times}}
\newcommand{\RN}{(R/N)^{\times}}

\newcommand{\function}[3]{%
    {#1:#2\to#3}%
}

\newcommand{\functionarray}[5]{%
    {\begin{array}[t]{lccc}
        #1: & #2 & \to     & #3 \\
            & #4 & \mapsto & #5
    \end{array}}%
}

\title{\bfseries $k$-th Power Residues in Algebras over Commutative CNC Rings}

\author[1]{João Vitor Barbosa de Oliveira
    \thanks{%
        E-mail:
        \href{mailto:autor1@universidade1.br}
        {\texttt{joao.vb.mat@gmail.com}}%
    }%
}

\author[2]{Fernanda D. de Melo Hern\'andez
    \thanks{
        E-mail:
        \href{mailto:autor2@universidade2.br}
        {\texttt{fdmelo@uem.br}}%
    }
}

\author[3]{C\'esar A.Hern\'andez Melo
    \thanks{ 
        E-mail:
        \href{mailto:autor3@universidade3.br}
        {\texttt{cahmelo@uem.br}}%
    }%
}

\author[4]{Julio A.Dias de Mattos
    \thanks{%
        E-mail:
        \href{mailto:autor4@universidade4.br}
        {\texttt{julio98atilio@gmail.com}}%
    }%
}

\affil[1]{Departamento de Matemática, Universidade Estadual de Maringá,
Av. Colombo, 5790, Maringá, PR, 87020-900, Brasil}

\date{}
\begin{document}

\maketitle

\begin{abstract}
In this paper, we study $k$-th power residues in commutative rings, with particular emphasis on their lifting from quotients by nil ideals. Under a suitable invertibility condition on $k$, we characterize invertible $k$-th power residues, establish bijections between the corresponding sets of $k$-th roots, and obtain cardinality formulas in the finite case. These results are then extended to commutative, unital $R$-algebras that are free as $R$-modules, where a CNC chain of $R$ induces a CNC chain in the algebra.

\end{abstract}
\section{Introduction}

The study of power residues is a classical topic in number theory and ring theory. Given a commutative ring with identity $R$ and a positive integer $k$, we say that $a\in R$ is a \emph{$k$-th power residue} when the equation $X^k=a$ has a solution in $R$. For $k=2$, we recover the usual notion of a quadratic residue, which originated in the works of Fermat, Euler, Lagrange, and Legendre and continues to arise in various algebraic and arithmetic problems (\cite{chowla1976class, burgess1963note, lev2017quadratic, petrov2020proof}).

If $N$ is an ideal of $R$, the canonical projection $R\to R/N$ maps $k$-th power residues of $R$ to $k$-th power residues of $R/N$. The converse is not true in general, and thus the problem of determining conditions under which a solution of $X^k=a$ modulo $N$ can be lifted to a solution in $R$ arises naturally. In \cite{resquadratic}, this problem was studied for invertible quadratic residues in a class of rings equipped with a chain of ideals satisfying the chain, nilpotency, and characteristic conditions, referred to collectively as the CNC condition. This class had already been used in the study of units, idempotents, and versions of Euler's and Fermat's theorems by means of lifting methods \cite{unitsrecursive,onidenpotents,fermat}.

The aim of this paper is to extend the results of \cite{resquadratic} to power residues of arbitrary order. Under the assumptions that $N$ is a nil ideal of $R$ and that $k+N$ is invertible in $R/N$, we show that the invertible $k$-th power residues can be recovered from the quotient ring. We also establish a bijective correspondence between the solution sets of the equations under consideration in $R$ and in $R/N$. In the finite case, this correspondence makes it possible to determine both the number of invertible power residues and the number of solutions of each equation $X^k=a$.

The method is extended to chains of ideals whose successive quotients are nil ideals and to finite direct products of rings. In the first case, the properties can be transported successively to the original ring; in the second, the problem reduces to the study of each coordinate. These descriptions yield natural applications to finite commutative rings, their decomposition into local rings, and, by means of the Chinese Remainder Theorem, the ring $\mathbb{Z}_n$.

We also consider power residues that are not necessarily invertible. In this setting, the CNC condition allows the use of a multiplicative map between successive quotients to construct $k$-th power residues in $R$ from known power residues in $R/N_1$. In this way, the method previously used for quadratic residues is adapted to the case of an arbitrary positive exponent.

Finally, we study the case of free algebras over CNC rings. This allows the results to be applied to various classes of algebras, including polynomial rings, direct products, and, under suitable assumptions, group algebras and twisted group algebras \cite{Passman1977,polcinobook}.
\section{Basic Facts}

Given a ring $R$, we denote by $R^{\times}$ the group of units of $R$. When $R$ has a nil ideal $N$, we can recover $\RU$ from the unit group of the quotient ring $R/N$, as shown below:
\begin{proposition}\label{Prop ideal nil e invertiveis}
\cite[Proposition 2.1]{unitsrecursive}
    Let $R$ be an associative ring with identity and $N$ a nil ideal of
    $R$. Consider the canonical homomorphism
    $\function{\pi}{R}{R/N}$. Then:
    \begin{enumerate}
        \item $\pi(f)=f+N\in (R/N)^{\times}$ if, and only if,
        $f+N\subseteq R^{\times}$;
        \item\label{Item 2,Prop ideal nil e invertiveis}
        If $R$ is finite, then
        $|R^{\times}|=|N||(R/N)^{\times}|$.
    \end{enumerate}
\end{proposition}
We say that an element $a$ of a ring $R$ is a
\emph{$k$-th power residue} if there exists an element $b\in R$
such that $b^k=a$, or, equivalently, if the equation $X^k=a$
has a solution in $R$.

In \cite{resquadratic}, the authors showed that the quadratic
residues in $R$ can be determined from those in $R/N$, where
$N$ is a nil ideal of $R$. We generalize this result to
$k$-th power residues for arbitrary $k$.

\begin{proposition}\label{Prop bijecao eta k}
    Let $R$ be a commutative ring, $N\subseteq R$ a nil ideal,
    $k\in\mathbb{N}$, with $k\geq 1$, and $b,a\in R$ satisfying:
    \begin{enumerate}
        \item\label{pro eta conc 1} $(b+N)^k=a+N$;
        \item\label{pro eta conc 2} $kb^{k-1}+N\in(R/N)^{\times}$.
    \end{enumerate}
    Then the map $\eta:b+N\to a+N$, defined by
    $\eta(b+n)=(b+n)^k$, is a bijection.
\end{proposition}

\begin{proof}
    Condition (\ref{pro eta conc 1}) ensures that $\eta$ is
    well-defined.

    To prove injectivity, suppose that
    $\eta(b+n_1)=\eta(b+n_2)$, that is,
    \begin{align}\label{eq hip inicial prop fundamental}
        (b+n_1)^k=(b+n_2)^k
        \iff (b+n_1)^k-(b+n_2)^k=0.
    \end{align}
    Expanding the powers, we obtain
    \begin{align}
        &(b+n_1)^k-(b+n_2)^k \notag\\
        &=
        b^k+\sum_{i=1}^{k}\binom{k}{i}b^{k-i}n_1^i
        -\left[
        b^k+\sum_{i=1}^{k}\binom{k}{i}b^{k-i}n_2^i
        \right]\notag\\
        &=
        kb^{k-1}(n_1-n_2)
        +\sum_{i=2}^{k}\binom{k}{i}b^{k-i}
        (n_1^i-n_2^i).\label{eq 3}
    \end{align}

    For each $i\geq 2$, we have
    \[
        n_1^i-n_2^i
        =(n_1-n_2)\theta_i,
    \]
    where
    \[
        \theta_i=
        n_1^{i-1}+n_1^{i-2}n_2+\cdots+n_1n_2^{i-2}
        +n_2^{i-1}\in N.
    \]
    Therefore, substituting this expression into (\ref{eq 3})
    and using (\ref{eq hip inicial prop fundamental}), we obtain
    \begin{align*}
        0
        &=(n_1-n_2)kb^{k-1}
        +(n_1-n_2)
        \sum_{i=2}^{k}\binom{k}{i}b^{k-i}\theta_i\\
        &=(n_1-n_2)\left(
        kb^{k-1}+
        \sum_{i=2}^{k}\binom{k}{i}b^{k-i}\theta_i
        \right).
    \end{align*}

    Let
    \[
        \theta=
        \sum_{i=2}^{k}\binom{k}{i}b^{k-i}\theta_i.
    \]
    Since $\theta_i\in N$ for every $i\geq 2$ and $N$ is an
    ideal, we have $\theta\in N$. Thus,
    \[
        kb^{k-1}+\theta+N=kb^{k-1}+N
        \in(R/N)^{\times}.
    \]
    By Proposition \ref{Prop ideal nil e invertiveis}, it follows
    that $kb^{k-1}+\theta\in R^{\times}$. Hence,
    $n_1-n_2=0$, that is, $n_1=n_2$. Therefore, $\eta$ is
    injective.

    We now prove surjectivity. Let $a+n\in a+N$, with $n\in N$.
    We need to find $m\in N$ such that
    $(b+m)^k=a+n$. Since $(b+N)^k=a+N$, there exists
    $n_0\in N$ such that $b^k=a+n_0$. Thus,
    \begin{align*}
        \eta(b+m)
        &=(b+m)^k\\
        &=\sum_{j=0}^{k}\binom{k}{j}b^{k-j}m^j\\
        &=b^k+\sum_{j=1}^{k}\binom{k}{j}b^{k-j}m^j\\
        &=a+n_0+\sum_{j=1}^{k}\binom{k}{j}b^{k-j}m^j.
    \end{align*}

    Hence, $\eta(b+m)=a+n$ if, and only if,
    \begin{align}\label{eq equivalencia eq fm}
        \sum_{j=1}^{k}\binom{k}{j}b^{k-j}m^j=n-n_0.
    \end{align}
    Separating the term corresponding to $j=1$, we obtain
    \begin{align}\label{eq fm}
        kb^{k-1}m+
        \sum_{j=2}^{k}\binom{k}{j}b^{k-j}m^j
        =n-n_0.
    \end{align}

    By condition (\ref{pro eta conc 2}) and Proposition
    \ref{Prop ideal nil e invertiveis}, we know that
    $kb^{k-1}\in R^{\times}$. Let $c\in R$ be its inverse.
    Multiplying equation (\ref{eq fm}) by $c$, we obtain
    \begin{align}\label{eq fm 2}
        m+c\sum_{j=2}^{k}\binom{k}{j}b^{k-j}m^j
        =c(n-n_0).
    \end{align}

    Set $u=c(n-n_0)\in N$ and
    $\displaystyle c_j=c\binom{k}{j}b^{k-j}$, for $j\geq 2$.
    Thus, equation (\ref{eq fm 2}) can be rewritten as
    \begin{align}\label{eq fm 3}
        m=u-\sum_{j=2}^{k}c_jm^j.
    \end{align}

    Consider the map $F:N\to N$ defined by
    \[
        F(x)=u-\sum_{j=2}^{k}c_jx^j.
    \]
    Notice that $F$ is well-defined, since $u\in N$ and
    $x^j\in N$ for every $x\in N$ and $j\geq 2$.
    Finding a solution $m\in N$ to equation (\ref{eq fm 3})
    is equivalent to finding a fixed point of $F$.
    Moreover, any fixed point of $F$ satisfies
    $\eta(b+m)=a+n$, by the equivalences established above.

    To find a fixed point of $F$, consider the iterative process
    \[
        m_0=0,\qquad m_{i+1}=F(m_i),\quad i\geq 0.
    \]
    We will prove by induction that
    \[
        m_{i+1}-m_i\in\langle u^{i+1}\rangle,
    \]
    where $\langle u^{i+1}\rangle$ denotes the ideal generated by
    $u^{i+1}$.

    For $i=0$, we have
    \[
        m_1-m_0=F(0)-0=u\in\langle u\rangle.
    \]
    Now suppose that
    $m_i-m_{i-1}\in\langle u^i\rangle$, for some $i\geq 1$.
    Then,
    \begin{align*}
        m_{i+1}-m_i
        &=F(m_i)-F(m_{i-1})\\
        &=-\sum_{j=2}^{k}c_j(m_i^j-m_{i-1}^j).
    \end{align*}
    Since
    \[
        m_i^j-m_{i-1}^j
        =(m_i-m_{i-1})
        \sum_{t=0}^{j-1}m_i^{j-1-t}m_{i-1}^t,
    \]
    it follows that
    \[
        m_{i+1}-m_i
        =(m_i-m_{i-1})
        \left(
        -\sum_{j=2}^{k}c_j
        \sum_{t=0}^{j-1}m_i^{j-1-t}m_{i-1}^t
        \right).
    \]

    Observe that $m_i\in\langle u\rangle$ for every $i\geq 0$.
    Indeed, this is immediate for $i=0$. Moreover, if
    $m_i\in\langle u\rangle$, then
    \[
        m_{i+1}=u-\sum_{j=2}^{k}c_jm_i^j
        \in\langle u\rangle,
    \]
    which proves the assertion by induction.

    Consequently, the factor in parentheses in the expression
    for $m_{i+1}-m_i$ belongs to $\langle u\rangle$, since
    each monomial $m_i^{j-1-t}m_{i-1}^t$ has degree
    $j-1\geq 1$. Therefore,
    \[
        m_{i+1}-m_i
        \in\langle u^i\rangle\langle u\rangle
        =\langle u^{i+1}\rangle.
    \]
    This completes the induction.

    Since $N$ is a nil ideal and $u\in N$, there exists
    $t\geq 0$ such that $u^{t+1}=0$. By the inclusion proved
    above, we have
    \[
        m_{t+1}-m_t\in\langle u^{t+1}\rangle=(0).
    \]
    Hence, $m_{t+1}=m_t$, that is, $m_t$ is a fixed point of $F$.
    Thus, $m_t$ satisfies equation (\ref{eq fm 3}) and,
    consequently,
    $\eta(b+m_t)=a+n$.

    Since $a+n\in a+N$ was arbitrary, we conclude that $\eta$
    is surjective.
\end{proof}
We denote by $r_k(R)$ the set of $k$-th power residues and by $r_k(R^{\times})$ the invertible $k$-th power residues of a given ring $R$. The following result provides a sufficient condition for lifting power residues.
\begin{corollary}\label{Prop  k esimo residuos invertiveis de R e R/N}
Let $R$ be a commutative ring with identity and $N$ a nil ideal of $R$, and suppose that $k\in (R/N)^\times$. 
The following statements are equivalent:
\begin{enumerate}[label=(\arabic*)]
    \item $a+N\in r_k ((R/N)^\times)$;
    \item $a+N\subset r_k(R)^\times$;
    \item $a\in r_k(R^\times)$.
\end{enumerate}
\end{corollary}
\begin{proof}
    Clearly, $(3)\Rightarrow(2)\Rightarrow (1)$. Let us show that $(1)$ implies $(3)$. Indeed, take $a+N\in r_k\RN$; then there exists $b\in\RU$ such that 
    $(b+N)^{k}=a+N$. Observe that 
    \begin{align*}
        kb^{k-1}+N=(k+N)(b^{k-1}+N).
    \end{align*}
    Since $k+N,b^{k-1}+N\in\RN$, we have $kb^{k-1}+N\in\RN$. Hence, by Proposition 
    \ref{Prop bijecao eta k}, the correspondence $(b+n)\mapsto (b+n)^{k}$ between $b+N$ and $a+N$ is bijective. In particular, there exists $n_0\in N$ such that $(b+n_0)^{k}=a$. 
    Therefore, $a\in r_k(\RU)$.
    
\end{proof}
Given $a\in R$, we denote by $s_k(a)$ the set of all solutions of the equation $X^{k}=a$ in $R$. When $N$ is a nil ideal, there is a bijection between the sets $s_k(a)$ and $s_k(a+N)$, as shown below:
\begin{proposition}\label{Prop bij num de solucoes}
    Let $R$ be a commutative ring with identity, $N$ a nil ideal of $R$, and $k\in(R/N)^{\times}$. Suppose that $b\in a+N\in r_k((R/N)^{\times})$. There is a bijection between $s_k(b)$ and $s_k(a+N)$. In other words, there is a bijection between the solutions of the equation 
    \begin{align*}
        X^{k}=a, \ X\in R 
    \end{align*}
    and the solutions of the equation 
    \begin{align*}
        X^{k}=a+N, \ X\in R/N.
    \end{align*}
    In particular, if $R^{\times}$ is finite, $|s_k(a)|=|s_k(b)|=|s_k(a+N)|,\forall b\in a+N$.
\end{proposition}
\begin{proof}
    Indeed, define $\function{\phi}{s_k(b)}{s_k(a+N)}$ by 
$\phi(y)=y+N$. Observe that $\phi$ is well-defined because, if 
$y\in s_k(b)$, then $y^{k}=b$, which implies that $(y+N)^{k}=b+N=a+N$, that is, $y+N\in s_k(a+N)$. Let us prove that $\phi$ is injective. To this end, suppose that $\phi(y)=\phi(z)$, that is, $y+N=z+N\in s_k(a+N)=s_k(b+N)$. Since $y,z\in s_k(b)$, we have $y^{k}=z^{k}=b$. By Proposition \ref{Prop bijecao eta k}, the map 
$\function{\eta}{y+N}{b+N}$, given by $\eta(t)=t^{k}$, is bijective. Since 
$\eta(y)=\eta(z)=b$, we have $y=z$. Finally, given $z+N\in s_k(a+N)$, we have 
$(z+N)^{k}=a+N$, and hence there exists $n_0\in N$ such that $(z+n_0)^{k}=a$, with 
$\phi(z+n_0)=z+N$. Therefore, $\phi$ is surjective, which completes the proof.
\end{proof}
  \begin{proposition}\label{Coro residuos e cardinalidades} 
        Let $R$ be a commutative ring with finite $R^{\times}$, let $N$ be a nilpotent ideal of $R$, and let $\theta=|s_k(1+N)|$. Then:
        \begin{align}
        \label{eq 1 theta}\dfrac{|R^{\times}|}{|r_k(R^{\times})|}&=\dfrac{|(R/N)^{\times}|}{|r_k((R/N)^{\times})|}=\theta;\\
             \label{eq 2 theta}|r_k((R/N)^{\times})|&=\dfrac{|R^{\times}|}{|N|\,\theta};\\
             \label{eq 3 theta}|r_k(R^{\times})|&=\dfrac{|N||(R/N)^{\times}|}{\theta}.
        \end{align}
\end{proposition}        
        \begin{proof}
        Indeed, consider the group endomorphism 
        \begin{align*}
            \functionarray{\phi_k}{\RU}{\RU}{a}{a^{k}}.
        \end{align*}
        Observe that $\phi_k(\RU)=r_k(\RU)$; hence $\frac{\RU}{\ker(\phi_k)}\simeq r_k(\RU)$ and 
        $\ker(\phi_k)=s_k(1)$.
        Let $\phi_{k}^{N}$ denote the same endomorphism $\phi_k$, now considered on $\RN$. Likewise, we have $\frac{\RN}{\ker(\phi_{k}^{N})}\simeq r_k(\RN)$, with $\ker(\phi_{k}^{N})=s_k(1+N)$. By Proposition \ref{Prop bij num de solucoes}, the sets $s_k(1)$ and $s_k(1+N)$ are in bijection, from which the equality in (\ref{eq 1 theta}) follows.  

        By Proposition \ref{Prop ideal nil e invertiveis},
        \begin{align}
            \label{eq R e RN e N}|\RU|=|N||\RN|.
        \end{align}
        Thus, from (\ref{eq 1 theta}) and (\ref{eq R e RN e N}), 
        \begin{align*}
            |r_k(\RU)|=\dfrac{|\RU|}{\theta}=\dfrac{|N||\RN|}{\theta},
        \end{align*} 
        and equality (\ref{eq 3 theta}) follows. Finally, again from equation 
        (\ref{eq 1 theta}), 
        \begin{align*}
            |r_k((R/N)^{\times})|=\dfrac{|\RN|}{\theta}=\dfrac{\frac{|\RU|}{|N|}}{\theta}=\dfrac{|\RU|}{|N|\,\theta}.
        \end{align*}
        \end{proof}
        \begin{remark}\label{obs fibras do endomorfismo}
            If $a\in r_k(\RU)$, then $s_k(a)=\phi_k^{-1}(a)$; hence $s_k(a)$ is a fiber of the endomorphism $\phi_k$, and therefore $|s_k(a)|=|s_k(1)|$. Moreover, if $\xi\in s_k(a)$, then $s_k(a)=\xi s_k(1)$. That is, if the solutions of $X^{k}=1$ and one particular solution $\xi$ of $X^{k}=a$ are known, then all the other solutions of $X^{k}=a$ are of the form $\xi b$ with $b\in s_k(1)$.
        \end{remark}
        \begin{example}\label{ex anel local e residos}
            Let $R$ be a finite local ring with maximal ideal $M$. Then $M$ is a nilpotent ideal of $R$, and $R/M\simeq \bb{F}_{p^{n}}$ is its residue field, where $\bb{F}_{p^{n}}$ is the finite field with $p^{n}$ elements. Furthermore, the unit group of $R$ decomposes as a direct product 
            $\RU=(1+M)C_{p^{n}-1}$, where $1+M$ is a $p$-group and $C_{p^{n}-1}\simeq \bb{F}_{p^{n}}^{\times}$ is the cyclic group of order $p^{n}-1$. See \cite{binifinite,mcdonald} for details. Let $k>0$ be an integer such that $k\in R/N$. Fix a generator $g$ of $C_{p^{n}-1}$ and consider
            \begin{align}
                \functionarray{\phi_{k}}{C_{p^{n}-1}}{C_{p^{n}-1}}{g^{i}}{g^{ki}}. 
            \end{align}
            We have $g^{ik}=1=g^{0}$ if and only if $ik\equiv 0\pmod{p^{n}-1}$, and hence $\theta=\gcd(k,p^{n}-1)$. When $k=q$ is a prime number and $q\mid p^{n}-1$, we have $\theta=q$. Thus, by Proposition \ref{Coro residuos e cardinalidades}, we obtain:
            \begin{align*}
             |r_q((R/M)^{\times})|=\dfrac{p^{n}-1}{q}; \
             |r_q(R^{\times})|=\dfrac{|R^{\times}|}{q}=\dfrac{|M|(p^{n}-1)}{q}; \
             |R^{\times}|=|M|(p^{n}-1).
            \end{align*}
            In particular, when $R=\bb{Z}_{p^{m}}$ and $M=p\bb{Z}_{p^{m}}$, 
            $R/M\simeq \bb{F}_p$. We have $|M|=p^{m-1}$, $|(R/M)^{\times}|=p-1$, and 
            $\theta=\gcd(k,p-1)$, and we obtain once again 
            \begin{align*}
                |r_q(\bb{F}_p^{\times})|=\dfrac{p-1}{\gcd(k,p-1)}; \  |r_q(\bb{Z}_n)|=\dfrac{p^{m-1}(p-1)}{\gcd(k,p-1)}; \ 
                |\bb{Z}_n^{\times}|=p^{m-1}(p-1).
            \end{align*}
            When $\theta=1$, the endomorphism $\phi_k$ is in fact an automorphism and, therefore, for each $a\in \RU$ there is a unique solution to the equation $X^{k}=a$.
        \end{example}
Propositions \ref{Prop bij num de solucoes} and \ref{Coro residuos e cardinalidades} can be generalized to a collection of nil ideals.
\begin{proposition}\label{Prop cardinalidades em FN anel}
    Let $R$ be a commutative ring and let $0=N_{t}\subset N_{t-1}\subset\cdots\subset N_{2}\subset N_1$ be a collection of ideals of $R$ such that
    $N_i/N_{i+1}$ is a nil ideal of $R/N_{i+1}$ for each $i=1,\cdots, t-1$. Suppose that $k\in (R/N_1)^{\times}$. Then:
        \begin{enumerate}[label=(\alph*)]
        \item If $a\in r_k(R^{\times})$, then the sets $s_k(a+N_i)$ are all equinumerous with $s_k(a)$ for each $1\leq i\leq t-1$. In particular, if $R^{\times}$ is finite,
        \begin{align}
            |s_k(a)|=|r_k(a+N_1)|=\cdots=|s_k(a+N_{t-1})|=\theta,
        \end{align}
        where $\theta$ is the cardinality of the kernel of any one of the endomorphisms 
        \begin{align*}
            \functionarray{\phi_{k}^{N_i}}{(R/N_i)^{\times}}{(R/N_i)^{\times}}{z}{z^{k}}.
        \end{align*}
        \item Suppose that $R^{\times}$ is finite. Then
             \begin{align}
                |r_k((R/N_i)^{\times})|&=\frac{|(R/N_i)^{\times}|}{\theta}=\frac{|R^{\times}|}{|N_i|\,\theta};\\
                \dfrac{|(R/N_i)^{\times}|}{|r_k((R/N_i)^{\times})|}&=\theta, \ \forall i=1,\cdots,t\\
                |r_k(R^{\times})|&=|N_i|\,|r_k((R/N_i)^{\times})|.
            \end{align}
            In particular, 
            \begin{align}
                |\RU|=|N_1||r_k((R/N_1)^{\times})| \ \theta=.
            \end{align}
    \end{enumerate}
    \begin{proof}
        We prove (a). Indeed, since $a\in r_k(R^{\times})$, it follows from
        Corollary \ref{Prop  k esimo residuos invertiveis de R e R/N} that 
        $a+N_i\in r_k((R/N_i)^{\times})$ for each $i=1,\cdots, t-1$.  
        Moreover, since each $N_i/N_{i+1}$ is a nil ideal of $R/N_{i+1}$ and 
        \begin{align*}
            \frac{R/N_{i+1}}{N_i/N_{i+1}}\simeq R/N_i,
        \end{align*}
        it follows from Proposition \ref{Prop bij num de solucoes} that the sets 
        $s_k(a+N_1),\cdots,s_k(a+N_{t-1})$ are all equinumerous. Since $N_{t-1}$ is nil in $R$, another application of Proposition \ref{Prop bij num de solucoes} shows that $s_k(a)$ is equinumerous with $s_k(a+N_{t-1})$. 
        When $R^{\times}$ is finite, Remark \ref{obs fibras do endomorfismo} shows that all these sets have the same cardinality, which coincides with the cardinality of the kernel of any endomorphism $\phi_{k}^{N_i}$.
        
        The proof of (b) follows directly from (a) and Corollary \ref{Coro residuos e cardinalidades}.
    \end{proof}
\end{proposition}
\begin{remark}
    Observe that, in Proposition \ref{Prop cardinalidades em FN anel}, requiring $N_i/N_{i+1}$ to be a nil ideal of $R/N_{i+1}$ is equivalent to the following condition:
    \emph{For each $x\in N_i$, there exists a natural number $n_x$ such that $x^{n_x}\in N_{i+1}$.}
\end{remark}
        
\section{Power Residues in Product Rings}
In this section, we extend the concept of a $k$-th power residue to a finite direct product of rings. Fix an integer $m \in \mathbb{N}$ and a family of commutative rings with identity $R_1, \dots, R_m$. Suppose that, for each $i = 1, \dots, m$, $N_i$ is a nil ideal of $R_i$ and that the class $k+N_i \in (R_i/N_i)^{\times}$. We denote the product ring by $R = R_1 \times \dots \times R_m$.

First, observe that an element $(a_1, \dots, a_m)$ is a unit in $R$ if and only if each coordinate $a_i$ is a unit in $R_i$. Consequently, $(a_1, \dots, a_m) \in r_k(R^{\times})$ if and only if $a_i \in r_k(R_i^{\times})$ for every $i = 1, \dots, m$. By Proposition \ref{Prop  k esimo residuos invertiveis de R e R/N}, this occurs if and only if $a_i+N_i \in r_k((R_i/N_i)^{\times})$ for each $i$. In other words, 
\begin{align*}
    r_k(R^{\times}) = \prod_{i=1}^{m} r_k(R_i^{\times}).
\end{align*}
Thus,
\begin{align*}
    |r_k(R^{\times})| = \prod_{i=1}^{m} |r_k(R_i^{\times})|.
\end{align*}
Furthermore, if $R^{\times}$ is finite, the number of solutions of the equation
\begin{align*}
    (x_1, \dots, x_m)^{k} = (a_1, \dots, a_m), \quad x_i \in R_i,
\end{align*}
is equal to the product of the numbers of solutions of the independent equations $x_i^{k} = a_i$ for $1 \leq i \leq m$. By Proposition \ref{Prop bij num de solucoes}, this number of solutions in $R_i$ is precisely $|s_k(a_i)| = |s_k(a_i+N_i)|$. Therefore, we conclude that:
\begin{align*}
    |s_k(a_1, \dots, a_m)| = \prod_{i=1}^{m} |s_k(a_i+N_i)|.
\end{align*}
Finally, defining the constants $\theta_i = |s_k(a_i+N_i)|$ for each class $a_i+N_i \in r_k((R_i/N_i)^{\times})$, and recalling that $|R^{\times}| = \prod_{i=1}^{m} |R_i^{\times}|$, we can rewrite the total cardinality as:
\begin{align*}
    |r_k(R^{\times})| = \frac{\prod_{i=1}^{m} |N_i| |(R_i/N_i)^{\times}|}{\theta_1 \dots \theta_m} = \frac{|R^{\times}|}{\theta_1 \dots \theta_m}.
\end{align*}
We summarize these facts in the following proposition:
\begin{proposition}\label{Prop residuos produto cartesiano}
    Let $R_1, \dots, R_m$ be commutative rings with identity, let $N_i$ be a nil ideal of $R_i$, and let $k$ be a positive integer such that $k+N_i \in (R_i/N_i)^{\times}$ for each $i = 1, \dots, m$. Set $R = R_1 \times \dots \times R_m$. Then:
    \begin{enumerate}
        \item $(a_1, \dots, a_m) \in r_k(R^{\times})$ if and only if $a_i+N_i \in r_k((R_i/N_i)^{\times})$ for each $i = 1, \dots, m$;
        \item if $(a_1, \dots, a_m) \in r_k(R^{\times})$, then
        \begin{align}
            |s_k(a_1, \dots, a_m)| = |s_k(a_1+N_1)|\dots|s_k(a_m+N_m)|;
        \end{align}
        \item the cardinality of $r_k(R^{\times})$ satisfies:
        \begin{align}
            |r_k(R^{\times})| = \prod_{i=1}^{m} |N_i| |r_k((R_i/N_i)^{\times})|;
        \end{align}
        \item if $\theta_i = |s_k(a_i+N_i)|$ for each $a_i+N_i \in r_k((R_i/N_i)^{\times})$, then:
        \begin{align}
            |r_k(R^{\times})| = \frac{\prod_{i=1}^{m} |N_i| |(R_i/N_i)^{\times}|}{\theta_1 \dots \theta_m} = \frac{|R^{\times}|}{\theta_1 \dots \theta_m}.
        \end{align}
    \end{enumerate}
    \end{proposition}
    \begin{example}\label{Ex residuos em aneis finitos}
        It is well known that every finite commutative ring can be expressed as a direct product of local rings; see \cite{binifinite}, Theorem 3.1.4. Thus, 
        \begin{align*}
            R\simeq R_1\times\cdots\times R_m,
        \end{align*}
        where each $R_i$ is a local ring. Let $M_i$ be the maximal ideal of $R_i$, and let $R_i/M_i\simeq \bb{F}_{p_{i}^{n_i}}$ be the residue field of $R_i$. By Example \ref{ex anel local e residos}, 
        \begin{align*}
            \RU&\simeq R_1^{\times}\times\cdots\times R_m^{\times}\\
            &\simeq (1+M_1)C_{p_{1}^{n_1}-1}\times\cdots\times(1+M_m)C_{p_{m}^{n_m}-1}.
        \end{align*}
        Let $k$ be a positive integer satisfying $p_i\nmid k$ for each $i=1,\cdots, m$; then $k\in (R_i/N_i)^{\times}$ for each $i=1,\cdots,m$. For each $i$, let $\theta_i=\gcd(k,p_{i}^{n_i}-1)$. By Example \ref{ex anel local e residos}, 
        \begin{align*}
             |r_k((R/M_i)^{\times})|=\dfrac{p_{i}^{n_i}-1}{\theta_i}; \
             |r_k(R_i{\times})|=\dfrac{|R_i^{\times}|}{\theta_i}=\dfrac{|M_i|(p_{i}^{n_i}-1)}{\theta_i}; \
             |R_i^{\times}|=|M_i|(p_{i}^{n_i}-1).
        \end{align*}
        By Proposition \ref{Prop residuos produto cartesiano}, we obtain:
        \begin{align*}
            |r_k(R^{\times})| = \prod_{i=1}^{m} |M_i|\cdot \left(\dfrac{p_{i}^{n_i}-1}{\theta_i}\right)=\dfrac{|\RU|}{\theta_1\cdots\theta_m}.\\
        \end{align*}
        Furthermore, if $a:=(a_1,\cdots,a_m)\in r_k(R^{\times})$, then 
        $|s_k(a)|=\theta_1\dots\theta_m$. Also, by Corollary
        \ref{Prop  k esimo residuos invertiveis de R e R/N},
        \begin{align*}
            r_k(R^{\times})=\bigcup_{a_i+N_i\in r_k(R_i/N_i)}\left\{(a_1+N_1)\times\cdots\times(a_t+N_m)\right\}.
        \end{align*}
    \end{example}
    The next example is a special case of Example \ref{Ex residuos em aneis finitos}.
\begin{example}
    Let $n > 1$ be a positive integer with prime factorization $n = p_1^{n_1} p_2^{n_2} \dots p_m^{n_m}$. As in Example \ref{Ex residuos em aneis finitos}, $\mathbb{Z}_n \simeq \mathbb{Z}_{p_1^{n_1}} \times \mathbb{Z}_{p_2^{n_2}} \times \dots \times \mathbb{Z}_{p_m^{n_m}}$, with $R_i = \mathbb{Z}_{p_i^{n_i}}$, and observe that $N_i = p_i \bb{Z}_{p_i^{n_i}}$.
    Suppose that $q$ is a prime number distinct from each $p_i$. Then the class $q + N_i$ is a unit in $R_i/N_i$. Thus, the assumptions of Corollary \ref{Coro residuos e cardinalidades} are satisfied for the exponent $k = q$. We consider two main cases:
    \begin{itemize}
        \item \textbf{Case 1:}
        If $q \nmid (p_i - 1)$ for every $i = 1, \dots, t$, then the index $\theta_i = \gcd(q, p_i - 1)$ is equal to $1$ for each $i$. In this case, the power map $x \mapsto x^{q}$ is an automorphism, and we have $|r_q(\mathbb{Z}_n^{\times})| = \varphi(n)=|\mathbb{Z}_n^{\times}| = \prod_{i=1}^{m} p_i^{n_i-1}(p_i-1)$, where $\varphi$ denotes Euler's totient function. In particular, an $m$-tuple $(a_1, \dots, a_m)$ belongs to $r_q(\mathbb{Z}_n^{\times})$ if and only if $a_i \in r_q(R_i^{\times})$ for each $i$.
        \item \textbf{Case 2:}
        If there are exactly $d$ primes, say, after reordering, $p_1, \dots, p_d$, such that $q \mid (p_i - 1)$, then $\theta_i = q$ for $1 \leq i \leq d$ and $\theta_j = 1$ for $d+1 \leq j \leq m$. Thus, the total cardinality is reduced by the product of these indices:
        \begin{align*}
            |r_q(\mathbb{Z}_n^{\times})| = \frac{|\mathbb{Z}_n^{\times}|}{\theta_1 \dots \theta_d} = \frac{\prod_{i=1}^{m} p_i^{n_i-1}(p_i-1)}{q^d}.
        \end{align*}
    \end{itemize}
    In either case, if $(a_1, \dots, a_m) \in r_q(\mathbb{Z}_n^{\times})$, the number of $q$-th roots of this element is $|s_q(a_1, \dots, a_m)| = q^d$, where $d$ denotes the number of prime factors satisfying $p_i \equiv 1 \pmod q$.
\end{example}
\section{Power Residues in CNC Rings}
There is a particularly interesting class of rings, called \emph{CNC rings}, that allows properties to be lifted to a ring $R$ from successive quotients; this class is studied extensively in \cite{unitsrecursive, onidenpotents, fermat, resquadratic}.
This structure will allow us to extend the results to $k$-th power residues without having to assume that the elements under consideration are invertible.
Before introducing the concept of a CNC ring, we establish some technical results.

\begin{lemma}\label{Lema potencia p de uma soma  em N}
    Let $R$ be a commutative ring and $N$ a nonzero nilpotent ideal of $R$ with nilpotency index $t$ in $R$. 
    Given a prime number $p\geq t$, $n\in N$, and $a\in R$, there exists 
    $r\in R$ such that:
    \begin{align*}
        (a+n)^{p}=a^{p}+pnr.
    \end{align*}
\end{lemma}
\begin{proof}
    Since $n^{t}=0$, 
    \begin{align*}
        (a+n)^{p}=\sum_{j=0}^{p}\binom{p}{j}a^{p-j}n^{j}
        =a^{p}+\sum_{j=1}^{t-1}\binom{p}{j}a^{p-j}n^{j}.
    \end{align*}
    Since $p$ is prime, $p$ divides $\binom{p}{j}$ for each $1\leq j\leq p-1$.
    Moreover, since $t\leq p$,
    \begin{align*}
        (a+n)^{p}=a^{p}+pn(k_1a^{p-1}+\dots+k_{t-1}a^{p-t+1}n^{t-2}),
    \end{align*}
    where $k_i=\binom{p}{i}/p$. Finally, it suffices to 
    set $r=k_1a^{p-1}+\dots+k_{t-1}a^{p-t+1}n^{t-2}$, and the result follows.
\end{proof}
\begin{proposition}\label{Prop fun H}
    Let $R$ be a commutative ring and $N$ a nonzero nilpotent ideal of $R$ with nilpotency index $t$ in $R$. 
    Assume that there exists a natural number $s>1$ such that 
    $sN=\{sn:n\in N\}=\{0\}$ and such that all prime factors of $s$ are 
    greater than or equal to the nilpotency index $t$ of $N$. The function 
    \begin{align*}
        \functionarray{H}{R/N}{R}{x+N}{x^{s}}
    \end{align*}
    is well-defined and multiplicative; that is, it satisfies 
    $H((x+N)(y+N))=H(x+N)H(y+N)$.
\end{proposition}
\begin{proof}
Let $p_1,\dots, p_m$ be the primes, not necessarily distinct, 
 in the factorization of $s$, with 
$p_i\geq t$. Since $y+N=x+N$, there exists $n\in N$ such that $y=x+n$. 
By Lemma \ref{Lema potencia p de uma soma em N}, 
\begin{align*}
    y^{p_1}=(x+n)^{p_1}=x^{p_1}+p_1nr_1.
\end{align*}
Similarly, 
\begin{align*}
    (y^{p_1p_2})=x^{p_1p_2}+p_2(p_1nr_1)r_2.
\end{align*}
Continuing in the same manner, we see that there exist $r_1,\dots, r_m\in R$ such 
that 
\begin{align*}
    y^{p_1p_2\dots p_m}=x^{p_1p_2\dots p_m}+p_1p_2\dots p_mn(r_1\dots r_m).
\end{align*}
That is, $y^{s}=x^{s}+sh$,
where $h=p_1p_2\dots p_mnr_1\dots r_m\in N$. The condition $sN=0$ implies that $y^{s}=x^{s}$,
that is, $H$ is well-defined. 
Since $R$ is commutative, $H$ is multiplicative, as desired.
\end{proof}
As a consequence, using $H$, we can obtain $k$-th power residues in
$R$ from a $k$-th power residue in $R/N$. 
\begin{corollary}
    Under the assumptions of Proposition \ref{Prop fun H},
    if $a+N$ is a $k$-th power residue in $R/N$, then $a^{s}$ is a $k$-th power residue in $R$.
\end{corollary}
\begin{proof}
    It suffices to observe that, if $(g+N)^{k}=a+N$, then 
$(g^{s})^{k}=H(g+N)^{k}=H(a+N)=a^{s}$.
\end{proof}

\begin{definition}\label{defi CNC}
    We say that a ring $R$ is a \textbf{CNC ring} if there exists a
    collection $\{N_1,\dots, N_t\}$ of ideals of $R$ satisfying:
    \begin{enumerate}[label=(\arabic*)]
        \item \textbf{Chain Condition}: $0=N_t\subset N_{t-1}
        \subset\dots\subset N_2\subset N_1\subset R$;
        \item \textbf{Nilpotency Condition}: for each $i=1,\dots,t-1$, 
        there exists $t_i\geq 2$ such that $N_i^{t_i}\subset N_{i+1}$;
        \item \textbf{Characteristic Condition}: for each $i=1,\dots,t-1$,
        there exists $s_i\geq 1$ such that $s_iN_i\subset N_{i+1}$. 
        In addition, the prime factors of $s_i$ are greater than or equal to
        $t_i$.
    \end{enumerate} 
\end{definition}
The least number $t_i$ satisfying the nilpotency condition 
will be called the \emph{nilpotency index of the ideal $N_i$ relative to the ideal $N_{i+1}$}. Similarly, the least number $s_i$ satisfying the characteristic condition will be called the 
\emph{characteristic of the ideal $N_i$ relative to the ideal $N_{i+1}$}.
The nilpotency and characteristic conditions in the preceding definition may be stated as follows: 
\begin{enumerate}[label=(\arabic*'), start=2]
    \item The nilpotency condition is equivalent
     to the following condition: 
     for $i = 1, 2, \dots, t-1$, $N_i/N_{i+1}$ is a nilpotent ideal of index $t_i$ in the ring $R/N_{i+1}$;
     \item The characteristic condition is equivalent to the following condition: 
     for $i = 1, 2, \dots, t-1$, there exists a natural number $s_i \geq 1$ such that $s_i(N_i/N_{i+1}) = 0$ in the ring $R/N_{i+1}$.
\end{enumerate}
We can now state the following result:
\begin{theorem}\label{Teo CNC e k residuos}
Let $R$ be a CNC ring with respect to the chain of ideals
$0=N_t\subset N_{t-1}
        \subset\dots\subset N_2\subset N_1\subset R$,
and, for each $i=1,\ldots,t-1$, let $s_i$ be the characteristic of the ideal
$N_i$ relative to the ideal $N_{i+1}$. If $a+N_1$ is a $k$-th power residue in $R/N_1$, then, for each
$j=1,\ldots,t-1$,
\begin{align}
a^{s_1s_2\cdots s_j}+N_{j+1}
\end{align}

is a $k$-th power residue in $R/N_{j+1}$. In particular,
\begin{align}
a^{s_1s_2\cdots s_t}
\end{align}
is a $k$-th power residue in $R$. More precisely, if $b\in R$ is such that
\begin{align}
(b+N_1)^k=a+N_1,
\end{align}
then
\begin{equation}\label{eq poten de g s1s2...st}
\left(b^{s_1s_2\cdots s_t}\right)^k=
a^{s_1s_2\cdots s_t}.
\end{equation}
\end{theorem}
\begin{proof}
For each $i=1,\ldots,t$, we have
$$
R/N_i
\simeq
\frac{R/N_{i+1}}{N_i/N_{i+1}}.
$$
Since the chain satisfies the nilpotency and characteristic conditions,
Proposition \ref{Prop fun H} shows that, for each $i=1,\ldots,t-1$, the
map
$$
H_i:R/N_i\longrightarrow R/N_{i+1},
\qquad
H_i(x+N_i)=x^{s_i}+N_{i+1},
$$
is well-defined and multiplicative.
Indeed, let $b\in R$ be such that $(b+N_1)^k=a+N_1.$ Since $H_1$ is multiplicative, we have $H_1((b+N_1)^k)=H_1(a+N_1),$ and therefore $(b^{s_1}+N_2)^k=a^{s_1}+N_2.$. Hence, $a^{s_1}+N_2$ is a $k$-th power residue in $R/N_2$. Applying $H_2$ to the last equality, we obtain 
$(b^{s_1s_2}+N_3)^k=a^{s_1s_2}+N_3,$ and thus $a^{s_1s_2}+N_3$ is a $k$-th power residue in $R/N_3$. Proceeding successively, we obtain, for each $j=1,\ldots,t$,
$$
\left(b^{s_1s_2\cdots s_j}+N_{j+1}\right)^k
=
a^{s_1s_2\cdots s_j}+N_{j+1}.
$$
Since $N_{t+1}={0}$, taking $j=t$ gives
$$
\left(b^{s_1s_2\cdots s_t}\right)^k
=
a^{s_1s_2\cdots s_t}.
$$
Therefore, $a^{s_1s_2\cdots s_{t-1}}$ is a $k$-th power residue in $R$.
\end{proof}
\section{Applications}
In this section, we apply the preceding results to particular classes of rings. First, we consider nonreduced rings, in which the powers of a nilpotent ideal provide a natural CNC chain. We then study algebras over CNC rings and show that a nonzero unital $R$-algebra that is free as an $R$-module inherits the CNC chain of $R$. Consequently, the preceding results extend to a broad family of commutative free $R$-algebras. Moreover, when the rank is finite, the cardinalities can be expressed explicitly in terms of the rank and the cardinalities of the ideals of $R$.
\subsection{Nonreduced Rings}
A ring $R$ is said to be nonreduced if it contains nilpotent elements and therefore has nilpotent ideals. When $R$ is a nonreduced ring and we take a nilpotent ideal $N$ of $R$, we can apply Theorem \ref{Teo CNC e k residuos} to the chain of ideals 
$0=N^{t}\subset N^{t-1}\subset\cdots\subset N$, where $t$ is the nilpotency index of $N$. 
\begin{proposition}\label{Prop aplicacao CNC ideais nil}
Let $R$ be a commutative ring and $N$ a nilpotent ideal of $R$, with nilpotency index $t\geq 2$ in $R$. Then:
\begin{enumerate}
    \item Let $s>1$ be the characteristic of the quotient ring $R/N$. If $a+N\in r_k(R/N)$, then $a^{s^{t-1}}\in r_k(R)$. More precisely, if there exists $b\in R$ such that $(b+N)^{k}=a+N$, then $(b^{s^{t-1}})^{k}=a^{s^{t-1}}$.
    \item Assume additionally that $k\in \RN$. Then:
    \begin{enumerate}
        \item $a+N\in r_k((R/N)^\times)$
            if and only if $a+N\subset r_k(R^\times)$;
        \item  $|r_k(R^\times)|
            =|N|\,|r_k((R/N)^\times)|$;
        \item If $a+N\in r_k((R/N)^\times)$, then
        \[
            |s_k(a)|
            =|s_k(a+N^{t-1})|
            =\cdots
            =|s_k(a+N)|;
        \]
        \item If $\theta=|s_k(a+N)|$ with $a+N\in r_k((R/N)^\times)$, then
        \[
            |(R/N^{i+1})^\times|
            =\theta\,
            |r_k((R/N^{i+1})^\times)|.
        \]
        In particular,
        \[
            |R^\times|=\theta\,|r_k(R^\times)|.
        \]
    \end{enumerate}
\end{enumerate}
\end{proposition}
\begin{proof}
    Indeed, it was proved in \cite{unitsrecursive} that the collection $\{N,N^{2},\cdots,N^{t-1}\}$ satisfies the CNC conditions with $s_i=s$ and $t_i=2$ for each $i=1,\cdots,t-1$. Therefore, the result follows from Theorem \ref{Teo CNC e k residuos}.
\end{proof}
\begin{corollary}
Let $R$ be a commutative ring and $c$ a nilpotent element of $R$, with nilpotency index $t\geq 2$ in $R$. Then:
\begin{enumerate}
    \item Let $s>1$ be the characteristic of the quotient ring $R/\langle c\rangle$. If $a+\langle c\rangle\in r_k(R/\langle c\rangle)$, then $a^{s^{t-1}}\in r_k(R)$. More precisely, if there exists $b\in R$ such that $(b+\langle c\rangle)^{k}=a+\langle c\rangle$, then $(b^{s^{t-1}})^{k}=a^{s^{t-1}}$.
    \item Assume additionally that $k\in (R/\langle c\rangle)^{\times}$. Then:
    \begin{enumerate}
        \item $a+\langle c\rangle\in r_k((R/\langle c\rangle)^\times)$
            if and only if $a+\langle c\rangle\subset r_k(R^\times)$;
        \item  $|r_k(R^\times)|
            =|\langle c\rangle|\,|r_k((R/\langle c\rangle)^\times)|$;
        \item If $a+\langle c\rangle\in r_k((R/\langle c\rangle)^\times)$, then
        \[
            |s_k(a)|
            =|s_k(a+\langle c^{t-1}\rangle)|
            =\cdots
            =|s_k(a+\langle c\rangle)|;
        \]
        \item If $\theta=|s_k(a+\langle c \rangle)|$ with $a+\langle c\rangle\in r_k((R/\langle c\rangle)^\times)$, then
        \[
            |(R/\langle c^{i+1}\rangle)^\times|
            =\theta \
            |r_k((R/\langle c^{i+1}\rangle)^\times)|.
        \]
        In particular,
        \[
            |R^\times|=\theta \ |r_k(R^\times)|.
        \]
    \end{enumerate}
\end{enumerate}
\end{corollary}
\begin{proof}
Since $\langle c\rangle$ is a nilpotent ideal of $R$, the result follows directly from Proposition \ref{Prop aplicacao CNC ideais nil}.
\end{proof}

\subsection{Algebras over CNC Rings}
The aim of this section is to obtain a family of $R$-algebras satisfying Theorem \ref{Teo CNC e k residuos}. 

\begin{proposition}\label{Prop CNC e algebras}
Let $R$ be a commutative ring with identity and suppose that
\begin{align*}
0=N_{t}\subset N_{t-1}\subset\cdots\subset N_2\subset N_1\subset R
\end{align*}
is a CNC chain of ideals of $R$. For each $i\in\{1,\ldots,t-1\}$, let $t_i\geq 2$ and $s_i\geq 1$ be such that $N_i^{t_i}\subseteq N_{i+1}$ and $s_iN_i\subseteq N_{i+1}$. If $A$ is a nonzero unital $R$-algebra that is free as an $R$-module, then
\begin{align}\label{eq cadeia cnc na algebra}
0=N_{t}A\subset N_{t-1}A\subset\cdots\subset N_2A\subset N_1A\subset A
\end{align}
is a CNC chain of ideals of $A$. In particular, the ideals in this chain are pairwise distinct.
\end{proposition}
\begin{proof}
 Let $\mathcal{B}=\{e_\lambda\}_{\lambda\in\Lambda}$ be a basis of $A$ as an $R$-module.
For each ideal $I$ of $R$, consider the extended ideal
\begin{align*}
IA=\left\{\sum_{j=1}^{m}x_ja_j:m\geq 1,\ x_j\in I,\ a_j\in A\right\}.
\end{align*}
Since $R1_A\subseteq Z(A)$, the set $IA$ is a two-sided ideal of $A$. Furthermore, $IA=\bigoplus_{\lambda\in\Lambda}Ie_\lambda$. 
We now show that extension to $A$ preserves strict inclusions. If $J\subsetneq I$ are ideals of $R$, then
\begin{align*}
\frac{IA}{JA}\cong\bigoplus_{\lambda\in\Lambda}\left(\frac{I}{J}\right)e_\lambda
\end{align*}
as $R$-modules. Since $I/J\neq 0$ and $\Lambda\neq\varnothing$, the right-hand side is nonzero. Hence, $JA\subsetneq IA$. Applying this argument to each inclusion $N_{i+1}\subsetneq N_i$, we obtain $N_{i+1}A\subsetneq N_iA$ for every $1\leq i\leq t-1$. Finally, $N_t=0$ implies $N_t A=0$. Therefore,
\begin{align*}
0=N_{t}A\subset N_{t-1}A\subset\cdots\subset N_1A\subset A
\end{align*}
is a chain of distinct ideals of $A$.
It remains to verify the nilpotency and characteristic conditions. For any ideal $I$ of $R$ and any integer $m\geq 1$, we have $(IA)^m=I^mA$. Indeed, since the elements of $R$ are central in $A$, we have
\begin{align*}
(x_1a_1)\cdots(x_ma_m)=(x_1\cdots x_m)(a_1\cdots a_m)\in I^mA
\end{align*}
for $x_1,\ldots,x_m\in I$ and $a_1,\ldots,a_m\in A$. This shows that $(IA)^m\subseteq I^mA$. Conversely, each generator of $I^mA$ satisfies
\begin{align*}
(x_1\cdots x_m)a=(x_11_A)\cdots(x_{m-1}1_A)(x_ma)\in(IA)^m,
\end{align*}
and hence $I^mA\subseteq(IA)^m$. Therefore, $(IA)^m=I^mA$.
Taking $I=N_i$ and $m=t_i$, we obtain $(N_iA)^{t_i}=N_i^{t_i}A\subseteq N_{i+1}A$. Hence, $N_iA/N_{i+1}A$ is a nilpotent ideal of $A/N_{i+1}A$, with nilpotency index at most $t_i$. Likewise, $s_i(N_iA)=(s_iN_i)A\subseteq N_{i+1}A$, so $s_i$ annihilates the ideal $N_iA/N_{i+1}A$, which completes the proof.
\end{proof}
    When $R$ is a CNC ring and $A$ is a unital $R$-algebra, we cannot guarantee that $A$ is CNC. For example, we may have $N_1\subset Ann_R(A)$, in which case the chain given in (\ref{eq cadeia cnc na algebra}) collapses to a single ideal, namely the zero ideal of $A$. Consider the following example:
\begin{example}
Let $R=\mathbb Z_8$ and consider the CNC chain
\begin{align*}
0=N_3\subsetneq N_2=4\mathbb Z_8\subsetneq N_1=2\mathbb Z_8\subsetneq R.
\end{align*}
Take the algebra $A=(R/N_1)[X]\simeq\mathbb F_2[X]$, with the $R$-algebra structure induced by the canonical homomorphism $\function{\pi}{R}{R/N_1}$. Since the kernel of $\pi$ is $N_1$, the algebra $A$ is not faithful and
\begin{align*}
N_1A=N_2A=N_3A=0.
\end{align*}
Thus, the entire chain arising from $R$ collapses in $A$. 
\end{example} 
    If, however, we assume that $A$ is a faithful $R$-algebra, then $A$ satisfies the CNC conditions by the same arguments given in Proposition \ref{Prop CNC e algebras}; nevertheless, we may still have $N_iA=N_{i+1}A$. 
    
As a direct consequence of Proposition \ref{Prop CNC e algebras}, we have:
\begin{corollary}
    Let $R$ be a CNC ring. The following rings are also CNC:
    \begin{enumerate}
        \item $M_n(R)$, the ring of $n\times n$ matrices, and $T_n(R)$, the ring of $n\times n$ triangular matrices;
        \item $R^{n}$, the direct product of $n$ copies of $R$;
        \item $R[X_1,\cdots, X_n]$, the polynomial ring in $n$ indeterminates; 
        \item the group algebra $RG$ and the twisted group algebra $R^{t}G$. See \cite{onidenpotents, Passman1977,polcinobook};
        \item $\bigcup_{i\in \bb{N}}{R[X_1,\cdots,X_i]}$, the polynomial ring in infinitely many indeterminates.
    \end{enumerate}
\end{corollary}
\begin{corollary}\label{Coro residuos e algebras}
    Let $A$ be a commutative, unital, faithful, and free $R$-algebra. Suppose that the chain of ideals
\begin{align*}
0=N_{t}\subset N_{t-1}\subset\cdots\subset N_2\subset N_1\subset R
\end{align*}
satisfies the CNC conditions. Then 
\begin{align}\label{eq cadeia cnc na algebra corolario}
0=N_{t}A\subset N_{t-1}A\subset \cdots\subset N_2A\subset N_1A\subset A
\end{align}
is a chain of ideals of $A$ satisfying the CNC condition, with the parameters of $N_iA$ less than or equal to those of $N_i$. Furthermore, if $a+N_1A$ is a $k$-th power residue in $A/(N_1A)$, then, for each
$j=1,\ldots,t-1$,
\begin{align}
a^{s_1s_2\cdots s_j}+N_{j+1}A
\end{align}
is a $k$-th power residue in $A/(AN_{j+1})$. In particular,
\begin{align}
a^{s_1s_2\cdots s_{t-1}}
\end{align}
is a $k$-th power residue in $A$. More precisely, if $b\in A$ is such that
\begin{align}
(b+N_1A)^k=a+N_1A,
\end{align}
then
\begin{equation}
\left(b^{s_1s_2\cdots s_{t-1}}\right)^k=
a^{s_1s_2\cdots s_{t-1}}.
\end{equation}
\end{corollary}
\begin{proof}
    This is a direct consequence of Theorem \ref{Teo CNC e k residuos} together with Proposition \ref{Prop CNC e algebras}.
\end{proof}
\begin{proposition}\label{Prop cardinalidades em algebra finita livre}
Let $R$ be a commutative CNC ring with respect to the chain
\begin{align*}
0=N_t\subset N_{t-1}\subset\cdots\subset N_2\subset N_1\subset R,
\end{align*}
and let $A$ be a commutative, unital $R$-algebra that is free of finite rank $d\geq1$. Suppose that $k+N_1\in(R/N_1)^\times$ and, for each $i$, write $N_iA:=J_i$. Then:
\begin{enumerate}[label=(\alph*)]
\item If $a\in r_k(A^\times)$, then, for each $i=1,\ldots,t-1$, the map
\begin{align*}
\rho_i:s_k(a)\longrightarrow s_k(a+J_i), \ x\longmapsto x+J_i
\end{align*}
is bijective.
Consequently, the sets $s_k(a),s_k(a+J_1),\ldots,s_k(a+N_{t-1}A)$ are all equinumerous. If $A^\times$ is finite, then
\begin{align*}
|s_k(a)|=|s_k(a+J_1)|=\cdots=|s_k(a+N_{t-1}A)|=\theta,
\end{align*}
where $\theta$ is the cardinality of the kernel of any one of the endomorphisms
\begin{align*}
\phi_k^{J_i}:\left(A/J_i\right)^\times&\longrightarrow
\left(A/J_i\right)^\times,&z&\longmapsto z^k,
\qquad i=1,\ldots,t.
\end{align*}
\item Suppose that $A^\times$ is finite. Then, for every $i=1,\ldots,t-1$,
\begin{align*}
\left|r_k\left(\left(A/J_i\right)^\times\right)\right|
&=\frac{\left|\left(A/J_i\right)^\times\right|}{\theta}
=\frac{|A^\times|}{|N_i|^d \ \theta},\\
\frac{\left|\left(A/J_i\right)^\times\right|}
{\left|r_k\left(\left(A/J_i\right)^\times\right)\right|}&=\theta,\\
|r_k(A^\times)|&=|N_i|^d\left|r_k\left(\left(A/J_i\right)^\times\right)\right|.
\end{align*}
In particular,
\begin{align*}
|A^\times|
&=\theta \ |N_1|^d|r_k((A/J_1)^\times)|,\\
|r_k(A^\times)|
&=|N_1|^d|r_k((A/J_1)^\times)|.
\end{align*}
\end{enumerate}
\end{proposition}
\begin{proof}
    To prove (a), we show that $k\in (A_i)^{\times}$. Indeed, since $k$ is invertible in $R/N_1$, there exists $u\in R$ such that 
    $ku-1_R\in N_1$; hence $(ku-1_R)1_A\in J_1$, and therefore 
    $(ku)1_A+J_1=1_A+J_1$, that is, $k\in(A/J_1)^{\times}$.
    Thus, the proof of (a) follows entirely from Proposition \ref{Prop cardinalidades em FN anel}. 
    
    We now prove (b). Indeed, since $k\in(A/J_1)^{\times}$ and, for each $i$, $(J_i)/(N_{i+1}A)$ is a nil ideal of $A/(N_{i+1}A)$, Proposition \ref{Prop cardinalidades em FN anel} shows that 
    $a\in r_k(A^{\times})$ if and only if $a+J_1\in r_k(A/(J_i)^{\times})$ and, in this case, the sets $s_k(a+J_1),\cdots, s_k(a+J_{t-1}),s_k(a)$ are all equinumerous. In particular, if $A^{\times}$ is finite, all these sets have cardinality $\theta$, where $\theta$ is the cardinality of the kernel of any endomorphism $\phi_{k}^{J_i}$. Thus, 
    \begin{align*}
        |A^{\times}|=|J_i||(A/J_i)^{\times}|.
    \end{align*}
    Moreover, since $A$ is free of rank $d$, if a basis $\{e_1,\cdots,e_d\}$ of $A$ over $R$ is fixed, then $J_i=\bigoplus_{\lambda=1}^{d}N_ie_\lambda$. Hence, 
    \begin{align}\label{eq 1 algebra e nil}
        |J_i|=|N_i|^{d} \ \text{and} \ 
        |(A/J_i)^{\times}|=\dfrac{|A^{\times}|}{|J_i|}=\dfrac{|A^{\times}}{|N_i|^{d}}.
    \end{align}
    Also, 
    \begin{align}\label{eq 2 algebra e nil}
        r_k((A/J_i)^{\times})=\dfrac{|(A/J_i)^{\times}|}{\theta}.
    \end{align}
    Substituting (\ref{eq 1 algebra e nil}) into (\ref{eq 2 algebra e nil}), we obtain
    \begin{align*}
      |r_k((A/J_i)^{\times})|=\dfrac{|A^{\times}|}{|N_i|^{d} \ \theta},
    \end{align*}
    and finally,
    \begin{align*}
        |r_k(A^{\times})|=|J_i||r_k((A/J_i)^{\times})|=
        |N_i|^{d}|r_k((A/J_i)^{\times})|.
    \end{align*}
\end{proof}

\begin{remark}
The finiteness of the rank is not used in item \textup{(a)}: this part remains valid for every nonzero commutative unital $R$-algebra that is free as an $R$-module. In item \textup{(b)}, finite rank makes it possible to recover the cardinality of the extended ideal from the formula $|J_i|=|N_i|^d$.
\end{remark}
\begin{example}
    Let $R$ be a commutative ring with identity and $G$ a finite group. The group ring $RG$ is a free $R$-algebra with basis $G$; see \cite{polcinobook}. Furthermore, if $N$ is an ideal of $R$, then $N(RG)=NG$. Thus, $0=N_t\subset N_{t-1}\subset\cdots\subset N_1\subset R$ is a chain of ideals of $R$ satisfying the CNC conditions. Consequently,
    \begin{align*}
        0=N_tG\subset N_{t-1}G\subset\cdots\subset N_1G\subset RG
    \end{align*}
    is a chain of ideals of $RG$ satisfying the CNC conditions, and we are under the assumptions of Corollary \ref{Coro residuos e algebras}. We have: 
    \begin{enumerate}
        \item Let $s_i$ be the characteristic of the ideal $N_i$ relative to $N_{i+1}$. If $a+N_1G$ is a $k$-th power residue in $(R/N_1)G$, then $a^{s_1s_2\cdot s_{t-1}}$ is a $k$-th power residue in $RG$. More precisely, if $b\in RG$ is such that $(b+N_1G)^{k}=a+N_1G$, then 
        \begin{align}
            (b^{s_1s_2\cdots s_{t-1}})^{k}=a^{s_1s_2\cdots s_{t-1}}. 
        \end{align}
        
        \item Assume further that $G$ is finite and abelian. Then $RG$ is a free $R$-algebra of finite rank, and hence, by Proposition \ref{Prop cardinalidades em algebra finita livre}, we have:
        \begin{enumerate}
            \item $a+N_1G\in r_k(((R/N_1)G)^{\times})$ if and only if $a+N_1G\subset r_k((RG)^{\times})$;
            \item $|r_k((RG)^{\times})|=|N_1|^{|G|}||r_k(((R/N_1)G)^{\times})$;
            \item If $a+N_1G\in r_k(((R/N_1)G)^{\times})$, then
            \begin{align}
                |s_k(a)|=|s_k(a+N_{t-1}G)|=\cdots=|s_k(a+N_1G)|.
            \end{align}
            \item We have $|s_k(a+N_1G)|=\theta$ for each $a+N_1G\in r_k(((R/N_1)G)^{\times})$ and 
            \begin{align}
                |r_k((R/N_{i+1})G)^{\times}|=\theta \ |r_k(((R/N_{i+1})G)^{\times}).
            \end{align}
        \end{enumerate}
    \end{enumerate}
\end{example}
The next example provides a way to describe the set of power residues explicitly from the description of the algebra $RC_3$ in terms of its primitive idempotents. For the study of the characterization of $RC_3$ by means of idempotents, we recommend \cite{polcinobook,polcinoidenpotents}.
\begin{example}
Let 
\begin{align*}
    A=\bb{F}_qC_3\simeq\dfrac{\bb{F}_q[X]}{\langle X^{3}-1\rangle}
\end{align*}
and suppose that $q\equiv 1\pmod{3}$. We study the invertible cubic residues of the $\bb{F}_q$-algebra $A$. Indeed, since $q\equiv 1\pmod{3}$, it follows that $X^{3}-1\mid X^{q}-X$, and therefore there exists a primitive cube root of unity $\omega\in\bb{F}_q$. Furthermore, 
\begin{align*}
    e_0=\frac{1}{3}(1+g+g^{2}), \,
    e_1=\frac{1}{3}(1+\omega^{2}g+\omega g^{2}),\, \text{and} \
    e_2=\frac{1}{3}(1+\omega g+\omega^{2}g^{2})
\end{align*}
are primitive orthogonal idempotents of $A$, and therefore every element of 
$A$ has a unique expression of the form 
\begin{align*}
    a_0e_0+a_1e_1+a_2e_2
\end{align*}
for suitable $a_i\in \bb{F}_q$. Furthermore, 
\begin{align*}
    A^{\times}=\{a_0e_0+a_1e_1+a_2e_2;\ a_i\in \bb{F}_q^{\times}\} \ \text{and} \ 
    r_3(A^{\times})=\{c_0e_0+c_1e_1+c_2e_2;\ c_i\in r_3(\bb{F}_q^{\times})\}.
\end{align*}
Also, by Example \ref{ex anel local e residos}, 
\begin{align*}
    |r_3(\bb{F}_q^{\times})|=\frac{q-1}{3}.
\end{align*}
Consequently, 
\begin{align*}
    |A|=q^{3},\,|A^{\times}|=(q-1)^{3},\,|\ker(\phi_3)|=3^{3}=27\, \text{and} \
    |r_3(A^{\times})|=\left(\dfrac{q-1}{3}\right)^{3}.
\end{align*}

Now let $R$ be a finite local ring with maximal ideal $M$ and residue field $R/M\simeq\bb{F}_q$. Let $p=\operatorname{char}(\bb{F}_q)$, suppose that $t\geq 2$ is the nilpotency index of $M$, and consider the chain
\begin{align*}
    0=M^t\subset M^{t-1}\subset\cdots\subset M^2\subset M\subset R,
\end{align*}
which is CNC with parameters $t_i=2$ and $s_i=p$ for each $i=1,\ldots,t-1$. Consequently,
\begin{align*}
 0=M^tC_3\subset M^{t-1}C_3\subset\cdots\subset M^2C_3\subset MC_3\subset RC_3
\end{align*}
is a CNC chain of ideals of $RC_3$. Furthermore,
\begin{align*}
    \dfrac{RC_3}{MC_3}\simeq (R/M)C_3\simeq\bb{F}_qC_3=A.
\end{align*}
Since $MC_3$ is nilpotent, the idempotents $e_0,e_1,e_2$ admit unique lifts $E_0,E_1,E_2\in RC_3$, respectively. See, for example, \cite{onidenpotents}. These lifts remain primitive and orthogonal and satisfy
\begin{align*}
    E_0+E_1+E_2=1
    \qquad\text{and}\qquad
    E_i+MC_3=e_i
\end{align*}
for each $i=0,1,2$. Explicitly, the root $\omega$ admits a unique lift $\widetilde{\omega}\in R$ such that
\begin{align*}
    \widetilde{\omega}+M=\omega
    \qquad\text{and}\qquad
    \widetilde{\omega}^{3}=1.
\end{align*}
Hence, we can write
\begin{align*}
    E_0=\frac{1}{3}(1+g+g^2),\,
    E_1=\frac{1}{3}(1+\widetilde{\omega}^{2}g+\widetilde{\omega}g^2),\, \text{and} \ 
    E_2=\frac{1}{3}(1+\widetilde{\omega}g+\widetilde{\omega}^{2}g^2).
\end{align*}
In particular, every element of $RC_3$ has a unique expression of the form
\begin{align*}
    a_0E_0+a_1E_1+a_2E_2.
\end{align*}
On the other hand, since $3+M\in(R/M)^{\times}$, 
\begin{align*}
    r_3(R^{\times})
    =\{a\in R^{\times};\ a+M\in r_3(\bb{F}_q^{\times})\}.
\end{align*}
Using the lifted idempotents $E_0,E_1,E_2$, we obtain the following description of all invertible cubic residues of $RC_3$:
\begin{align*}
    r_3((RC_3)^{\times})
    =\{a_0E_0+a_1E_1+a_2E_2;\ a_i\in r_3(R^{\times})\}.
\end{align*}
For each $i=1,\ldots,t$, write
\begin{align*}
    E_j^{(i)}=E_j+M^iC_3
\end{align*}
for $j=0,1,2$. The elements $E_0^{(i)},E_1^{(i)},E_2^{(i)}$ are primitive orthogonal idempotents of
\begin{align*}
    \dfrac{RC_3}{M^iC_3}\simeq (R/M^i)C_3.
\end{align*}
Consequently,
\begin{align*}
    r_3\left(\left(\dfrac{RC_3}{M^iC_3}\right)^{\times}\right)
    =\{a_0E_0^{(i)}+a_1E_1^{(i)}+a_2E_2^{(i)};
    \ a_j\in r_3((R/M^i)^{\times})\}.
\end{align*}
Also, by Proposition \ref{Prop cardinalidades em algebra finita livre},
\begin{align*}
    |r_3((R/M^i)^{\times})|
    =|M/M^i|\dfrac{q-1}{3}
\end{align*}
and
\begin{align*}
    |(R/M^i)^{\times}|=|M/M^i|(q-1).
\end{align*}
Therefore, for each $i=1,\ldots,t$,
\begin{align*}
    \left|\left(\dfrac{RC_3}{M^iC_3}\right)^{\times}\right|
    &=|M/M^i|^3(q-1)^3,\\
    \left|r_3\left(\left(\dfrac{RC_3}{M^iC_3}\right)^{\times}\right)\right|
    &=|M/M^i|^3\left(\dfrac{q-1}{3}\right)^3.
\end{align*}
In particular, since $M^t=0$, we have
\begin{align*}
    |RC_3|&=|R|^3=q^3|M|^3,\\
    |(RC_3)^{\times}|&=|M|^3(q-1)^3,\\
    |r_3((RC_3)^{\times})|&=|M|^3\left(\dfrac{q-1}{3}\right)^3.
\end{align*}
Finally, if
\begin{align*}
    a=a_0E_0+a_1E_1+a_2E_2\in r_3((RC_3)^{\times}).
\end{align*}
then
\begin{align*}
    s_3(a)=\{b_0E_0+b_1E_1+b_2E_2;\ b_i\in R^{\times}\text{ and }b_i^3=a_i\}.
\end{align*}
Since each $a_i\in r_3(R^{\times})$ has exactly three cube roots in $R^{\times}$, it follows that
\begin{align*}
    |s_3(a)|=3^3=27.
\end{align*}
\end{example}

\bibliographystyle{plain}
\bibliography{ref}
\end{document}